\documentclass[12pt]{article}

\usepackage[letterpaper, margin=1in]{geometry}

\usepackage{amssymb}%
\usepackage{amsmath}%
\usepackage{amsthm}%
\usepackage{xcolor}%
\usepackage{enumitem}
\usepackage{array}
\usepackage{longtable}
\usepackage{url}
\usepackage{graphicx}

\allowdisplaybreaks%

{\theoremstyle{plain}%
 \newtheorem{theorem}{Theorem}
 \newtheorem{corollary}[theorem]{Corollary}
 
 \newtheorem{proposition}[theorem]{Proposition}
 \newtheorem{lemma}[theorem]{Lemma}
 \newtheorem{fact}[theorem]{Fact}
}
{\theoremstyle{remark}
\newtheorem{remark}[theorem]{Remark}
}
{\theoremstyle{definition}
\newtheorem{definition}[theorem]{Definition}

}

\newcommand{\pref}{\operatorname{pref}}
\newcommand{\suf}{\operatorname{suf}}

\newcommand{\N}{\mathbb{N}}
\newcommand{\B}{B}
\newcommand{\bt}{\mathbf{t}}
\newcommand{\ps}{\mathrm{ps}}
\newcommand{\co}[1]{\overline{#1}}
\newcommand{\dec}{\partial}
\newcommand{\md}[1]{\mathtt{#1}}
\newcommand{\Kj}{K_J}
\newcommand{\even}{\mathsf{E}}
\newcommand{\odd}{\mathsf{O}}
\newcommand{\Ss}{\mathcal{S}}
\newcommand{\Ts}{\mathcal{T}}
\newcommand{\Us}{\mathcal{U}}
\newcommand{\Vs}{\mathcal{V}}
\newcommand{\Ws}{\mathcal{W}}
\newcommand{\Qs}{\mathcal{Q}}

\def\modd#1 #2{#1\ \mbox{\rm (mod}\ #2\mbox{\rm )}}

\begin{document}

\begin{center}
{\Large Period set complexity and a Morse--Hedlund-like theorem}

 \ 

{\textsc{Narad Rampersad}\footnote{Research of NR supported by NSERC grant 2025-04076.} and \textsc{Jeffrey  Shallit}\footnote{Research of JS supported by NSERC grant 2024-03725.} }

 \ 

\end{center}

\begin{abstract}
The \emph{period set} of a word $x$ is the set $P(x) = \{1\leq p < n : p \text{ is a period of } x\}$.
We introduce a new complexity function on infinite words, as follows:  for an infinite word ${\bf y}$,
we define the \emph{period set complexity function} $\rho^{\rm ps}_{\bf y}(n)$ to be the function that
counts the number of distinct period sets among all factors of ${\bf y}$ of length $n$. 
We show that the period set complexity function
satisfies a Morse--Hedlund-like theorem: namely, $\rho^{\rm ps}_{\bf y}(n)$ is bounded if and only if
${\bf y}$ is ultimately periodic.  We also explore the period set complexity
of $k$-automatic sequences.  We show that it is $k$-regular and we show how to compute it explicitly for
the Thue--Morse word.
\end{abstract}

\section{Introduction}
One standard way to characterize the complexity of an infinite word ${\bf x}$ is via the
\emph{complexity function} $\rho_{\bf x}(n)$, which counts the number of distinct factors (contiguous blocks) of ${\bf x}$
of length $n$.  Many other types of complexity functions for infinite words have been defined,
typically by specifying an equivalence relation on words of the same length and then counting
the number of distinct equivalence classes among factors of length $n$.  For instance, if we
define the \emph{abelian equivalence relation} by $u \sim_{\rm ab} v$ if the symbols of $u$ can
be rearranged to obtain $v$, then the \emph{abelian complexity function} is the function $\rho^{\rm ab}_{\bf x}(n)$
that counts the number of distinct $\sim_{\rm ab}$-equivalence classes among length-$n$ factors of ${\bf x}$.
Richomme, Saari, and Zamboni~\cite{RichommeSaariZamboni2011} have given a general treatment of
this complexity function.  Similarly, if we define the \emph{cyclic equivalence relation}
by $u \sim_{\rm cyc} v$ if $v$ is a cyclic shift of $u$, then the \emph{cyclic complexity function} 
is the function $\rho^{\rm cyc}_{\bf x}(n)$ that counts the number of distinct $\sim_{\rm cyc}$-equivalence classes among
length-$n$ factors of ${\bf x}$.  Cassaigne, Fici, Sciortino, and Zamboni~\cite{CassaigneFiciSciortinoZamboni2017}
have studied this complexity function.

In this paper we introduce a new complexity function that counts the number of distinct period sets
among length-$n$ factors of ${\bf x}$.  The \emph{period set} of a word $x$ is the set
$$P(x) = \{1\leq p < n : p \text{ is a period of } x\}.$$
For an infinite word ${\bf x}$, we define the \emph{period set complexity function}
$\rho^{\rm ps}_{\bf y}(n)$ to be the function that counts the number of distinct period sets among all
factors of ${\bf y}$ of length $n$. 

One motivation to introduce this complexity function comes from the work of
Guibas and Odlyzko~\cite{GuibasOdlyzko1981}.  They explored various questions concerning the period sets
of finite words.  They referred to the period set of a word as its \emph{autocorrelation}
and proved that the number of distinct autocorrelations of length $n$ is independent
of the alphabet size and is of the order $n^{\log n}$.  It was a
long-standing open problem to obtain more precise asymptotics on the number of
distinct period sets of length $n$; this was recently solved by Rivals, Sweering,
and Wang~\cite{RivalsSweeringWang2025}.  

One of the fundamental results concerning the complexity function
is the \emph{Morse--Hedlund theorem}~\cite{MorseHedlund1938}, which states that $\rho_{\bf x}(n)$ is bounded if and only if
${\bf x}$ is ultimately periodic.  For variants of the complexity function, a natural question
is whether the variant also characterizes ultimately periodic words; i.e., does the variant complexity
function satisfy a \emph{Morse--Hedlund-like} theorem?  For example, the cyclic complexity function
does satisfy a Morse--Hedlund-like theorem, whereas the abelian complexity function does not.
The first main result of this paper is that the period set complexity function
satisfies a Morse--Hedlund-like theorem.

We also study the general problem of computing the period set complexity of a well-studied family
of infinite words, namely the family of \emph{$k$-automatic sequences}.
We show that the period-set complexity of a $k$-automatic sequence is a \emph{$k$-regular sequence}
and we show how to compute it for the Thue--Morse word.
Gabric, Rampersad, and Shallit~\cite{GabricRampersadShallit2021} previously
studied the period sets of prefixes of Sturmian words and other infinite
words such as the Thue--Morse word; in this paper, we look at the period sets among all factors
of a given infinite word.

\subsection{Notation}
For a finite word $x$, we let $|x|$ denote its length.   Words are indexed starting at position $0$. The empty word is $\varepsilon$.  The factor of $x$ starting at position $i$ and ending at position $j$ is written $x[i..j]$.

\section{Preliminaries}\label{sec:main_prelim}

Given a word (string) $w$ of length $n$, a number $p \in \{1,\ldots,n-1\}$ is a
\emph{period} of $w$ if $w[i] = w[i+p]$ for $i=0,\ldots,n-p-1$.  Different authors
adopt different conventions as to whether $0$ and $n$ are periods of $w$.
Guibas and Odlyzko considered $0$ (but not $n$) to be a period of every word; this
allows them to define the \emph{autocorrelation} of a word $w$ to be the binary string
$s = s[0..n-1]$ defined by
\[s[i]=\begin{cases}
1, & \text{ if $i$ is a period of $w$;}\\
0, & \text{ otherwise.}\end{cases}\]
On the other hand, Gabric, Rampersad, and Shallit~\cite{GabricRampersadShallit2021},
for instance, considered $n$ (but not $0$) to be a period of every word.
Neither case is particularly important; here we omit {\it both\/} of them as ``trivial periods''
and define the \emph{period set} $P(w)$ of a word $w$ as the set of
its non-trivial periods.

We are interested in computing the number of distinct period sets among all factors of length
$n$ of a given infinite sequence ${\bf x}$.  We therefore define an equivalence relation
$\sim_{\rm ps}$ on words as follows: $u \sim_{\rm ps} v$ if $u$ and $v$ have the same length
and $P(u)=P(v)$.  For example,
$$010010001001 \sim_{\rm ps} 010011101001,$$
since
$$P(0100100\,010\,01) = P(0100111\,010\,01) = \{7, 10\}.$$
The \emph{period set complexity function} $\rho^{\rm ps}_{\bf x}(n)$ is the function that counts the number
of distinct $\sim_{\rm ps}$-equivalence classes among all factors of ${\bf x}$
of length $n$.  (This should not be confused with the existing term, \emph{periodicity complexity},
which refers to something else; the reader can see~\cite{Rampersad2023} for example.)

We also note the connection between periods and borders.  A word $w$ of length $n$ has a
\emph{border} $b$ if $b$ is a proper non-empty prefix of $w$ that is also a suffix
of $w$.  A word $w$ has period $p$, $1 \leq p < n$, if and only if it has a border
of length $n-p$ (see, e.g., \cite{Lothaire02}).
A word $w$ is \emph{unbordered} if $P(w) = \emptyset$.  Note that
all unbordered words of length $n$ belong to the same $\sim_{\rm ps}$
equivalence class.

For some results it will be more convenient to work with \emph{border sets}
rather than period sets.  Let $\B(w)\subseteq
\{1,\dots,n-1\}$ denote the set of lengths of borders of $w$; one has the
bijection
\begin{equation}\label{eq:duality}
p \in P(w) \iff n - p \in \B(w) \qquad (1 \le p \le n-1),
\end{equation}
Thus two words of the same length have the same period set
if and only if they have the same border set, and
$\rho^{\ps}_{\bf x}(n)$ equals the number of distinct border sets among
factors of ${\bf x}$ of length $n$.  

An infinite word ${\bf x}$ is \emph{recurrent} if every factor of ${\bf x}$ occurs infinitely often in
${\bf x}$.  We also define the \emph{recurrence function} $R_{\bf x}(n)$ as the smallest integer $m$
such that every factor of ${\bf x}$ of length $m$ contains at least one occurrence of each length-$n$
factor of ${\bf x}$.  If $R_{\bf x}(n)<\infty$ for all $n\geq 0$, then ${\bf x}$ is \emph{uniformly
recurrent}.

\section{A Morse--Hedlund-type theorem}\label{sec:mh}

The main result of this section is the following Morse--Hedlund-type theorem.

\begin{theorem}\label{thm:mh-main}
Let ${\bf x}$ be an infinite word.  Then
$\rho^{\rm ps}_{\bf x}(n)$ is bounded if and only if ${\bf x}$ is
ultimately periodic.
\end{theorem}

We first prove the easy direction of this theorem.

\begin{theorem}
If ${\bf x}$ is ultimately periodic then $\rho^{\rm ps}_{\bf x}(n)$ is bounded.
\end{theorem}

\begin{proof}
It suffices to show the result for purely periodic words.  Let ${\bf x}=u^\omega = uuu\cdots$,
where $|u|=p$ and $p$ is minimal.  The result is clear when $p=1$, so suppose
$p>1$.  Let $w$ be a factor of ${\bf x}$ of length $n$, where
$n\geq p$.  Write $n=ap+r$ where $r \in \N$ and $0 \leq r < p$.  Then
$$ P(w) = \begin{cases}\{p,2p,\ldots,ap\} \cup R, &\text{if }r>0;\\
    \{p,2p,\ldots,(a-1)p\} \cup R, &\text{if }r=0;\end{cases}$$
for some set $R$ containing no multiple of $p$.  We show that $|R|<p-1$.  Let $q\in R$.
By the Fine--Wilf theorem \cite{Fine&Wilf:1965}, we have $ap+r<p+q-1$, since otherwise
$w$ would have period $\gcd(p,q)<p$, contradicting the minimality of $p$.
We get $(a-1)p+r+1 < q < ap+r$, so $|R|<p-1$, as required.  It follows that $\rho^{\rm ps}_{\bf x}(n)$ is bounded.
\end{proof}

We split the proof of the converse into two cases: first we establish the
result in the case that ${\bf x}$ is recurrent, and then we show how
to obtain the result with this hypothesis removed.

\subsection{The recurrent case}\label{sec:rec}
We prove the following:

\begin{theorem}\label{thm:mh-like}
If ${\bf x}$ is recurrent and there is a constant $C$ such that $\rho^{\rm ps}_{\bf x}(n)\leq C$
for all $n$, then ${\bf x}$ is purely periodic.
\end{theorem}

This is a consequence of the following more explicit result.

\begin{theorem}\label{thm:mh-explicit}
If ${\bf x}$ is recurrent and not purely periodic, then for every $r$ there exists $d$ satisfying
$d \leq R_{\bf x}(R_{\bf x}(r))$ such that $\rho^{\rm ps}_{\bf x}(r+d)\geq \rho^{\rm ps}_{\bf x}(r)+1.$
\end{theorem}

\begin{proof}
Fix $r$, and suppose that
$\rho^{\rm ps}_{\bf x}(r) = c$.
Let 
$
  v_1,\dots,v_c
$
be length-$r$ factors
of ${\bf x}$ such that the sets
\[
  P(v_1),\dots,P(v_c)
\]
are pairwise distinct. These words represent all possible equivalence classes for $\sim_{\rm ps}$, among length-$r$
factors of ${\bf x}$.

Since ${\bf x}$ is recurrent, there is a factor $u$ of ${\bf x}$ containing occurrences of all the words
$v_1,\dots,v_{c}$, and furthermore $u$ occurs at least twice in ${\bf x}$. Let two occurrences of $u$ start at positions
$s$ and $s+d$, where $d>0$.  For each $j$, choose an occurrence of $v_j$ inside the first copy of $u$,
say beginning at offset $t_j$ from the start of that copy. Define the length-$(d+r)$ factor
\[
  X_j
  ={\bf x}[s+t_j..s+t_j+d+r-1],
\]
which begins with an occurrence of $v_j$ from the first copy of $u$ and ends with an occurrence of $v_j$
from the second copy of $u$.  It follows that $d$ is a period of $X_j$: indeed, $X_j$ has a border of
length $r$, namely $v_j$.

Now compare the period sets of $v_j$ and $X_j$. For $1\le p<r$, the following equivalence holds:
\[
  d+p\in P(X_j)
  \quad\Longleftrightarrow\quad
  p\in P(v_j).
\]
Indeed, $d+p$ is a period of $X_j$ exactly when $X_j$ has a border of length
\[
  (d+r)-(d+p)=r-p.
\]
But the prefix of $X_j$ of length $r-p$ is the prefix of the initial copy of $v_j$ of length $r-p$, and
the suffix of $X_j$ of length $r-p$ is the suffix of the final copy of $v_j$ of length $r-p$. These are
equal exactly when $v_j$ has a border of length $r-p$, which is equivalent to $p\in P(v_j)$.

Thus
\[
  P(X_j)\cap \{d+1,d+2,\dots,d+r-1\}
  = d+P(v_j).
\]
Consequently, if $P(v_i)\ne P(v_j)$, then $P(X_i)\ne P(X_j)$. Hence the length-$(d+r)$ factors
\[
  X_1,\dots,X_{c}
\]
have pairwise distinct period sets.  If $\rho^{\rm ps}_{\bf x}(d+r) = c$, then
the period sets $P(X_1),\dots,P(X_{c})$ exhaust all possible period sets of length-$(d+r)$ factors of ${\bf x}$.
However, each $P(X_j)$ contains $d$, which implies that every length-$(d+r)$ factor of ${\bf x}$ has period $d$.
We conclude that ${\bf x}$ is purely periodic with period $d$, which is a contradiction.

It must therefore be the case that $\rho^{\rm ps}_{\bf x}(d+r) \geq c+1$.  To complete the proof, it remains
to bound $d$.  To get such a bound, note that $|u| \leq R_{\bf x}(r)$, and consequently,
$d \leq R_{\bf x}(|u|) \leq R_{\bf x}(R_{\bf x}(r))$, as required.
\end{proof}

Next we state an important special case of Theorem~\ref{thm:mh-explicit}.  Recall that if there is a constant
$\alpha$ such that $R_{\bf x}(n) \leq \alpha n$ for all $n$, then we say that ${\bf x}$ is
\emph{linearly recurrent}.

\begin{corollary}\label{col:lin-rec}
If ${\bf x}$ is linearly recurrent and not purely periodic, then there exists $c>0$ such that
$\rho^{\rm ps}_{\bf x}(n) > c \log n$ infinitely often.
\end{corollary}

\begin{proof}
Suppose $R_{\bf x}(n) \leq \alpha n$ for all $n$.  Fix some $r$.  We see that there exists $d$ satisfying
$d \leq R_{\bf x}(R_{\bf x}(r)) \leq \alpha^2 r$ such that $\rho^{\rm ps}_{\bf x}(r+d)\geq \rho^{\rm ps}_{\bf x}(r)+1.$
Now iterate the argument, replacing $r$ with $r+d$, etc.
\end{proof}

\begin{remark}
    It seems unlikely that Corollary~\ref{col:lin-rec} states the best bound possible.  Is it true that if ${\bf x}$ is an aperiodic
word, there exists $c>0$ such that $\rho^{\rm ps}_{\bf x}(n) > n^c$
infinitely often?
\end{remark}

\subsection{The non-recurrent case}\label{sec:non-rec}
Now we lift the restriction that ${\bf x}$ be recurrent.  First, define
the \emph{orbit closure} $\Omega(\mathbf x)$ of ${\bf x} \in \Sigma^\omega$ as follows:
$$\Omega(\mathbf x) = \{{\bf y} \in \Sigma^\omega: \text{ every factor of } {\bf y} \text{ is a factor of } {\bf x}\}.$$

\begin{lemma}\label{lem:minimal-point}
For every infinite word $\mathbf x$, the set $\Omega(\mathbf x)$ contains a
uniformly recurrent word $\mathbf z$.  Furthermore, every factor of $\mathbf z$ 
is recurrent in $\mathbf x$.
\end{lemma}

\begin{proof}
The first statement is a well-known result; see, for example, \cite[Theorem~1.5.11]{Lothaire02}.
Let $x$ be a factor of $\mathbf z$.  Then $x$ occurs infinitely many times in $\mathbf z$,
so let $w=x\cdots x\cdots x$ be a factor of $\mathbf z$ containing arbitrarily many occurrences
of $x$.  Then $w$ is a factor of $\mathbf x$, so $x$ is recurrent in $\mathbf x$.
\end{proof}

The following elementary fact about periodic words is clear.

\begin{lemma}\label{lem:phases}
Let $\mathbf z$ be purely periodic with least period $q$.  If two length-$q$
factors of $\mathbf z$ occurring at positions $r$ and $s$ are equal,
then $r\equiv s\pmod q$.
\end{lemma}

To complete the proof of Theorem~\ref{thm:mh-main} it now suffices to prove
the following:

\begin{theorem}\label{thm:mh-nonrec}
Let $\mathbf x$ be an infinite word.  If there is a constant $C$ such that
$\rho^{\rm ps}_{\bf x}(n)\leq C$ for all $n$, then ${\bf x}$ is ultimately periodic.
\end{theorem}

\begin{proof}
By Lemma~\ref{lem:minimal-point} the set $\Omega(\mathbf x)$ contains a
uniformly recurrent word $\mathbf z$.  We have
$$\rho^{\rm ps}_{\bf z}(n) \leq \rho^{\rm ps}_{\bf x}(n) \leq C$$
for all $n \geq 0$, so by Theorem~\ref{thm:mh-like},
the recurrent word $\mathbf z$ is purely periodic.  Let $q$ be the
minimal period of $\mathbf z$.

Every factor, and hence every prefix, of $\mathbf z$ is a factor of
$\mathbf x$.  Furthermore, since $\mathbf x$ is aperiodic,
infinitely many prefixes of $\mathbf z$
are right special in $\mathbf x$ (a factor $u$ of $\mathbf x$
is \emph{right special} if both $ua$ and $ub$ occur in $\mathbf x$ for distinct
letters $a$ and $b$).

Consider lengths $K$ and $\ell$ with $\ell\geq 2K$.  Then there exist $i$ and $j$ with $i+\ell<j$
such that
\begin{itemize}
\item $\mathbf x[i..i+\ell-1]$ is a prefix of $\mathbf z$ with $\mathbf x[i+\ell]\neq \mathbf z[\ell]$, and
\item $\mathbf x[j..j+2K-1]$ is a prefix of $\mathbf z$.
\end{itemize}

Define
\[
  T_K
  =\{t\,:\, q\le t\le K,\ t\equiv \modd{2K-\ell} {q} \}.
\]
and for each $t\in T_K$, define
\[
  x_t
  =\mathbf x[i+\ell-t..j+2K-t-1].
\]
Consider the border sets $B(x_t)$ (and recall the bijection with
the period sets given in Eq.~\eqref{eq:duality}).  We will prove
\begin{equation}\label{eq:max-border}
  t=\max\bigl(B(x_t)\cap[1,K]\bigr).
\end{equation}
This makes the border sets $B(x_t)$ pairwise distinct as $t$ ranges over
$T_K$.

\medskip
\noindent\emph{Step 1: $t$ is a border length of $x_t$.}
The length-$t$ prefix $\pref_t(x_t)$ of $x_t$ starts at position $i+\ell-t$
and the length-$t$ suffix $\suf_t(x_t)$ of $x_t$ starts at position $j+2K-2t$.
These are both factors of $\mathbf z$.  One easily checks that $\ell-t \equiv 2K-2t \pmod q$.
This means that $\pref_t(x_t)$ and $\suf_t(x_t)$ occur in $\mathbf z$ at
positions congruent modulo $q$ and consequently that $\pref_t(x_t)=\suf_t(x_t)$.
Hence, $t$ is a border length of $x_t$, as required.

\medskip
\noindent\emph{Step 2: no $k$ with $t<k\le K$ is a border length of $x_t$.}
Suppose to the contrary that $\pref_k(x_t)=\suf_k(x_t)$.  Now $\suf_k(x_t)$
is a factor of $\mathbf z$ and hence $\pref_k(x_t)$ must be as well.
By Lemma~\ref{lem:phases}, the position of any occurrence of $\pref_k(x_t)$ in $\mathbf z$
is therefore determined modulo $q$.  However, the assumed mismatch $\mathbf x[i+\ell]\neq \mathbf z[\ell]$
breaks the $q$-periodicity and so $\pref_k(x_t)$ cannot be a factor of $\mathbf z$,
which is a contradiction.

We have thus established Eq.~\eqref{eq:max-border}.  Set $N:=|x_t|$.
Since for $t\in T_K$ the border sets $B(x_t)$ are distinct, we have
\[
\rho^{\rm ps}_{\bf x}(N) \geq |T_K| \geq \left\lfloor\frac{K-q+1}{q}\right\rfloor.
\]
Taking $K$ large enough so that $\left\lfloor(K-q+1)/q\right\rfloor > C$ gives
$\rho^{\rm ps}_{\bf x}(N) > C$, which is a contradiction.  This completes the
proof.
\end{proof}

\section{Period set complexity of automatic sequences}

A sequence ${\bf x} = (x_n)_{n \geq 0}$ is \emph{$k$-automatic}
if there is a deterministic finite automaton with output (DFAO)
that outputs $x_n$ when given the base-$k$ representation of $n$ as input.
The famous \emph{Thue--Morse} sequence is the sequence
$${\bf t} = 0110100110010110\cdots$$
defined by
\[{\bf t}[n]=\begin{cases}
1, & \text{ if the binary representation of $n$
    has an odd number of $1$'s};\\
    0, & \text{ otherwise.}\end{cases}\]

Here are the initial values of $\rho^{\rm ps}_{\bf t}(n)$, along with the
initial values of the usual complexity function $\rho_{\bf t}(n)$,
which just counts the total number of factors of ${\bf t}$ of length $n$.
\[
\begin{array}{|c|*{16}{c}|}
\hline
n & 0 & 1 & 2 & 3 & 4 & 5 & 6 & 7 & 8 & 9 & 10 & 11 & 12 & 13 & 14 & 15\\
\hline
\rho^{\rm ps}_{\bf t}(n) & 1 & 1 & 2 & 2 & 3 & 3 & 5 & 3 & 6 & 4 & 7 & 6 & 8 & 4 & 8 & 7\\% & 8 & 6 & 10 & 7 & 12 & 8 & 13
\hline
\rho_{\bf t}(n) & 1 & 2 & 4 & 6 & 10 & 12 & 16 & 20 & 22 & 24 & 28 & 32 & 36 & 40 & 42 & 44\\
\hline
\end{array}
\]

For example, the length $6$ period sets in ${\bf t}$ are as follows:
\[
\begin{array}{|c|c|c|c|}
\hline
w & P(w) & w & P(w)\\
\hline
001011 & \{\} & 110100 & \{\}\\
001100 & \{4, 5\} & 110010 & \{\}\\
001101 & \{\} & 110011 & \{4, 5\}\\
010110 & \{5\} & 101100 & \{\}\\
010011 & \{\} & 101101 & \{3, 5\}\\
010010 & \{3, 5\} & 101001 & \{5\}\\
011010 & \{5\} & 100101 & \{5\}\\
011001 & \{4\} & 100110 & \{4\}\\
\hline
\end{array}
\]
We see that there are $5$ distinct period sets---namely, $\{\},\{4\},\{5\},\{3,5\},\{4,5\}$.
The words with empty period sets are unbordered words.
Determining the set of lengths for which ${\bf t}$ has no unbordered factor
was an open problem of Currie and Saari~\cite{CurrieSaari2009} and was solved
by Go\v c, Henshall, and Shallit~\cite{GocHenshallShallit2013}.

We should note that the period set of a word $w$ is the same
as the period set of the complement of $w$, as well as its reversal.
Since the set of factors of the Thue--Morse word is closed under both
complement and reversal, we can see that all of these transformations
of a factor $w$ of ${\bf t}$  collapse into a single equivalence
class.  However, there are factors of ${\bf t}$ that are not related
by either complement or reversal that nevertheless have the same period set.
For instance we have
$$P(01001011001101001) = P(01001100101101001) = \{12, 15\}.$$

Table~\ref{tab:tm_per_sets} gives a list of the period sets of factors of ${\bf t}$ of length $n$
for some small values of $n$ (we have written the period sets as tuples
in round brackets rather than as sets with braces).
\begin{table}[htb]
\[
\begin{array}{|l|l|}
\hline
n & \text{period sets of ${\bf t}$ of length $n$}\\
\hline
0&\{()\}\\
1&\{()\}\\
2&\{(1), ()\}\\
3&\{(), (2)\}\\
4&\{(), (3), (2)\}\\
5&\{(), (3), (4)\}\\
6&\{(5), (4), (4, 5), (), (3, 5)\}\\
7&\{(6), (4), (5)\}\\
8&\{(6), (5, 7), (6, 7), (7), (), (4, 7)\}\\
9&\{(6), (7), (), (8)\}\\
10&\{(6), (8), (7, 9), (8, 9), (), (6, 9), (9)\}\\
11&\{(8), (8, 10), (6, 10), (10), (), (9)\}\\
12&\{(10, 11), (11), (8, 10), (6, 10), (10), (9, 11), (), (8, 11)\}\\
13&\{(8, 11), (12), (8), (10)\}\\
14&\{(12), (8), (12, 13), (10, 13), (8, 13), (10), (13), ()\}\\
15&\{(12), (8, 14), (10, 14), (14), (13), (), (12, 14)\}\\
16&\{(8, 14), (15), (10, 14), (14), (12, 15), (), (14, 15), (12, 14)\}\\
17&\{(12), (15), (12, 15), (14), (16), ()\}\\
18&\{(12), (12, 17), (14, 17), (15, 17), (14), (17), (16), (12, 15, 17), (), (16, 17)\}\\
19&\{(18), (12, 17), (16, 18), (17), (16), (14, 18), (12, 18)\}\\
\hline
\end{array}
\]
\caption{Period sets of ${\bf t}$}\label{tab:tm_per_sets}
\end{table}

An integer sequence ${\bf z}$ is \emph{$k$-regular} if there exist integer vectors
$v$ and $w$ and a set $\mathcal{M} = \{M_0, \ldots, M_{k-1}\}$
of integer matrices such that
$${\bf z}[n] = vM_{n_\ell}M_{n_{\ell-1}}\cdots M_{n_1}M_{n_0}w$$ 
where $n_\ell n_{\ell-1} \cdots n_1n_0$ is the base-$k$ representation
of $n$.  The triple $(v,\mathcal{M},w)$ is called a \emph{linear representation}
of ${\bf z}$.

\begin{theorem}\label{thm:k-reg}
Let ${\bf x}$ be a $k$-automatic sequence.  Then $\rho^{\rm ps}_{\bf x}(n)$
is a $k$-regular sequence.
\end{theorem}

We prove this theorem by illustrating, with the example of the Thue--Morse word,
how to compute a linear representation for $\rho^{\rm ps}_{\bf x}(n)$ using Walnut~\cite{Shallit2022}.
The following Walnut commands computes a linear representation for $\rho^{\rm ps}_{\bf t}(n)$:
\begin{verbatim}
def tm_per "p>0 & p<n & Aj j+p<n => T[i+j]=T[i+p+j]":
def tm_per_eq "Ap $tm_per(i,n,p) <=> $tm_per(j,n,p)":
def tm_per_nov "Aj j<i => ~$tm_per_eq(i,j,n)":
def tm_per_cmplx n "$tm_per_nov(i,n)":
\end{verbatim}
Here is what each command does:
\begin{itemize}
\item $\mathtt{tm\_per}(i,n,p)$ is a predicate that is True whenever $p$ is 
    a period of ${\bf t}[i..i+n-1]$;
\item $\mathtt{tm\_per\_eq}(i,j,n)$ is a predicate that is True whenever
    ${\bf t}[i..i+n-1]$ and ${\bf t}[j..j+n-1]$ have the same period set;
\item $\mathtt{tm\_per\_nov}(i,n)$ is a predicate that is True whenever
    ${\bf t}[i..i+n-1]$ is the first factor of ${\bf t}$ to have that
    particular period set (i.e., is a \emph{novel} occurrence of that period set);
\item $\mathtt{tm\_per\_cmplx}$ returns a linear representation that counts,
    as a function of $n$, the number of novel occurrences of length-$n$ period sets
    in ${\bf t}$.
\end{itemize}

The linear representation returned by $\mathtt{tm\_per\_cmplx}$ has dimension $145$;
after minimization it has dimension $21$.  Let $(v,(M_0,M_1),w)$ be the minimized
linear representation of $\rho^{\rm ps}_{\bf t}(n)$.  The matrices $M_0$ and $M_1$ are rather
large so we do not display them here.  The minimal polynomial of $M_0$ is the rather pleasant
\begin{equation}\label{min_poly}
m_0(x) = x^4(x + 1)(x - 1)^2(x^2 - x - 1),
\end{equation}
and the minimal polynomial of $M_1$ is $m_1(x) = x m_0(x)$.

Here are some  initial values of $\rho^{\rm ps}_{\bf t}$ evaluated at powers of $2$:
\[ 
    (\rho^{\rm ps}_{\bf t}(2^n))_{n \geq 0} = (1, 2, 3, 6, 8, 13, 20, 31, 48, 75, 118,
    187, 298, 477, 766, 1233, \ldots)
\]

\begin{theorem}\label{thm:tm_pow2}
We have
$$\rho^{\rm ps}_{\bf t}(2^n) = 2F_n + n - 2, \text{ for } n \geq 4,$$
where $F_n$ denotes the $n$-th Fibonacci number $(F_0 = 0, F_1 = 1, F_n = F_{n-1} + F_{n-2})$.
\end{theorem}

\begin{proof}
We have $\rho^{\rm ps}_{\bf t}(2^n) = vM_1M_0^nw$.  The sequence of powers of $M_0$, and hence, the
sequence $(\rho^{\rm ps}_{\bf t}(2^n))_{n \geq 0}$, satisfies a linear recurrence with minimal polynomial $m_0(x)$.
Let $\alpha = (1+\sqrt{5})/2$ and $\beta = (1-\sqrt{5})/2$ be the roots of the factor $x^2-x-1$ of $m_0(x)$.
From Eq.~\eqref{min_poly} we see that this linear recurrence has a general solution of the form
$$ \rho^{\rm ps}_{\bf t}(2^n) = A(-1)^n + Bn + C + D\alpha^n + E\beta^n, \text{ for } n \geq 4,$$
where $A,B,C,D,E$ are constants to be determined.  Using the computed values for $n=4,\ldots,8$,
we obtain a system of linear equations in the unknowns $A,B,C,D,E$, which we solve to find
$A=0$, $B=1$, $C=-2$, $D=2/\sqrt{5}$, and $E=-2/\sqrt{5}$.  We get
$$ \rho^{\rm ps}_{\bf t}(2^n) = n - 2 + 2\left(\frac{\alpha^n - \beta^n}{\sqrt{5}}\right) = 2F_n + n - 2, \text{ for } n \geq 4,$$
as required.
\end{proof}

In Section~\ref{sec:combin} we give a combinatorial explanation for this formula.

General results on the minimal growth of $k$-regular sequences give the following result,
which is similar to Corollary~\ref{col:lin-rec}.  It is weaker, in the sense of applying only to $k$-automatic sequences, but stronger in the sense of only demanding recurrence instead of linear recurrence.

\begin{proposition}
Let ${\bf x}$ be an aperiodic, recurrent $k$-automatic sequence.
Then there exists $c>0$ such that $\rho^{\rm ps}_{\bf x}(n) > c \log n$
infinitely often.
\end{proposition}

\begin{proof}
By Theorem~\ref{thm:mh-like}, the function $\rho^{\rm ps}_{\bf x}(n)$ is unbounded
and by Theorem~\ref{thm:k-reg} it is $k$-regular.  A result of Bell, Coons, and
Hare~\cite{BellCoonsHare2014} states that if a $k$-regular sequence $f(n)$ is unbounded
then there exists $c>0$ such that $|f(n)| > c \log n$ infinitely often.
\end{proof}

We can also analyze the period set complexity of the Fibonacci word in the
same way we did for the Thue--Morse word.  
The \emph{Fibonacci word}
$${\bf f} = 010010100100101001010010\cdots$$
is the fixed point of the morphism that maps $0\to 01$ and $1\to 0$.
It is \emph{Fibonacci-automatic}; i.e., its $n$-th term is the output of a DFAO
that takes as input the \emph{Fibonacci-base} representation of $n$.

Here are the initial values of $\rho^{\rm ps}_{\bf f}(n)$.
\[
\begin{array}{|c|*{16}{c}|}
\hline
n & 0 & 1 & 2 & 3 & 4 & 5 & 6 & 7 & 8 & 9 & 10 & 11 & 12 & 13 & 14 & 15\\
\hline
\rho^{\rm ps}_{\bf f}(n) & 1 & 1 & 2 & 2 & 2 & 4 & 3 & 3 & 4 & 4 & 5 & 4 & 4 & 7 & 5 & 6\\% & 7 & 5 & 7 & 6 & 5 & 8 & 7 & 9 & 8 & 
\hline
\end{array}
\]

Here are some  initial values of $\rho^{\rm ps}_{\bf f}$ evaluated at the Fibonacci numbers:
\[ 
    (\rho^{\rm ps}_{\bf t}(F_n))_{n \geq 2} = (1,2,2,4,4,7,8,12,15,21,27,37, \ldots).
\]

\begin{theorem}\label{thm:fibo}
For $n\geq 2$, we have
\[
\rho^{\rm ps}_{\bf f}(F_n) =
\begin{cases}
P_{n+6}-1, & \text{ if $n$ is even};\\
P_{n+6}, & \text{ if $n$ is odd},
\end{cases}
\]
where $P_n$ denotes the $n$-th Padovan number (i.e., $P_n = P_{n-2} + P_{n-3}$,
with $P_0 = 1$ and $P_1 = P_2 = 0$~\cite[OEIS A000931]{OEIS}).
\end{theorem}

\begin{proof} (Sketch.)
The sequence $\rho^{\rm ps}_{\bf f}(n)$ is \emph{Fibonacci-regular} and a linear representation (with respect to the Fibonacci-base)
$(v,(M_0,M_1),w)$ for it can be computed with Walnut in the same way we did for the Thue--Morse word.
Note that $(\rho^{\rm ps}_{\bf f}(F_n))_{n\geq 2} = (vM_1M_0^{n-2}w)_{n\geq 2}$ and hence satisfies a linear recurrence
with characteristic polynomial equal to the minimal polynomial $m_0(x)$ of $M_0$.  We compute
\begin{equation*}
m_0(x) = x^4(x + 1)(x - 1)(x^3 - x - 1).
\end{equation*}
The characteristic polynomial of the Padovan recurrence is $x^3 - x - 1$, and so
from the structure of $m_0(x)$ we see that for $n\geq 6$, we have $\rho^{\rm ps}_{\bf f}(F_n)=AQ_n+B+C(-1)^n$,
for some constants $A,B,C$ and some $(Q_n)$ satisfying the Padovan recurrence.  Taking $Q_n=P_{n+6}$ and using
the initial values, we solve and obtain $A=1$ and $B=C=-1/2$, which proves the claim.
\end{proof}

As it turns out, it is possible for a linearly recurrent sequence $\bf x$ to have
$\rho_{\bf x}^{\rm ps} (n)$ bounded above by a fixed constant, for infinitely many $n$.  One example is given by the regular paperfolding sequence ${\bf p} = 0010011000110110001001110011011 \cdots$ \cite{Davis&Knuth:1970}.
\begin{proposition}
If $n \geq 16$ is a power of 
$2$, or $n \geq 18$ is
of the form $2^k + 2$, then $\rho_{\bf p}^{\rm ps} (n) = 4$. 
\end{proposition}

\begin{proof}
We use the following {\tt Walnut} code, which actually proves two stronger claims:
\begin{itemize}
\item[(a)] If $n \geq 16$ is a power of $2$, then the only
possible period sets of a length-$n$ factor of $\bf p$ are $\emptyset$,
$\{n-1\}$, $\{n-3\}$, and
$\{n-5,n-1\}$, and all of them occur at least once.
\item[(b)] If $n \geq 18$ is of the form $2^k + 2$, then the only possible period sets of a length-$n$ factor of $\bf p$
are  $\{n-1\}$, $\{n-2\}$,
$\{n-3\}$, and $\{n-2,n-1\}$, and all of them occur at least once.
\end{itemize}
\begin{verbatim}
def pffactoreq "At t<n => P[i+t]=P[j+t]":

def pf_per "p>0 & p<n & Aj j+p<n => P[i+j]=P[i+p+j]":
def pf_per_eq "Ap $pf_per(i,n,p) <=> $pf_per(j,n,p)":
def pf_per_nov "Aj j<i => ~$pf_per_eq(i,j,n)":
def pf_per_cmplx n "$pf_per_nov(i,n)":

reg power2 msd_2 "0*10*":
def perset_empty "Ap ~$pf_per(i,n,p)":  
# period set empty
def perset_1 "$pf_per(i,n,n-1) & Ap $pf_per(i,n,p) => p+1=n":
# perset just {n-1}
def perset_3 "$pf_per(i,n,n-3) & Ap $pf_per(i,n,p) => p+3=n":
# perset just {n-3}
def perset_15 "$pf_per(i,n,n-1) & $pf_per(i,n,n-5) 
   & Ap $pf_per(i,n,p) => (p+1=n | p+5=n)":
# perset just {n-5,n-1}
def perset_2 "$pf_per(i,n,n-2) & Ap $pf_per(i,n,p) => p+2=n":
# perset just {n-2}
def perset_12 "$pf_per(i,n,n-1) & $pf_per(i,n,n-2) 
   & Ap $pf_per(i,n,p) => (p+1=n | p+2=n)":
# perset just {n-2,n-1}

eval test1 "An ($power2(n) & n>=16) => ((Ei $perset_empty(i,n)) 
   & (Ei $perset_1(i,n)) & (Ei $perset_3(i,n)) & (Ei $perset_15(i,n)))":
eval test2 "An,i ($power2(n) & n>=16) => ($perset_empty(i,n) | $perset_1(i,n) 
   | $perset_3(i,n) | $perset_15(i,n))":

eval test3 "An ($power2(n-2) & n>=18) => ((Ei $perset_1(i,n)) 
   & (Ei $perset_2(i,n)) & (Ei $perset_3(i,n)) & (Ei $perset_12(i,n)))":
eval test4 "An,i ($power2(n-2) & n>=18) => ($perset_1(i,n) 
   | $perset_2(i,n) | $perset_3(i,n) | $perset_12(i,n))":
\end{verbatim}
\end{proof}

\begin{figure}[htb]
\includegraphics[width=6.5in]{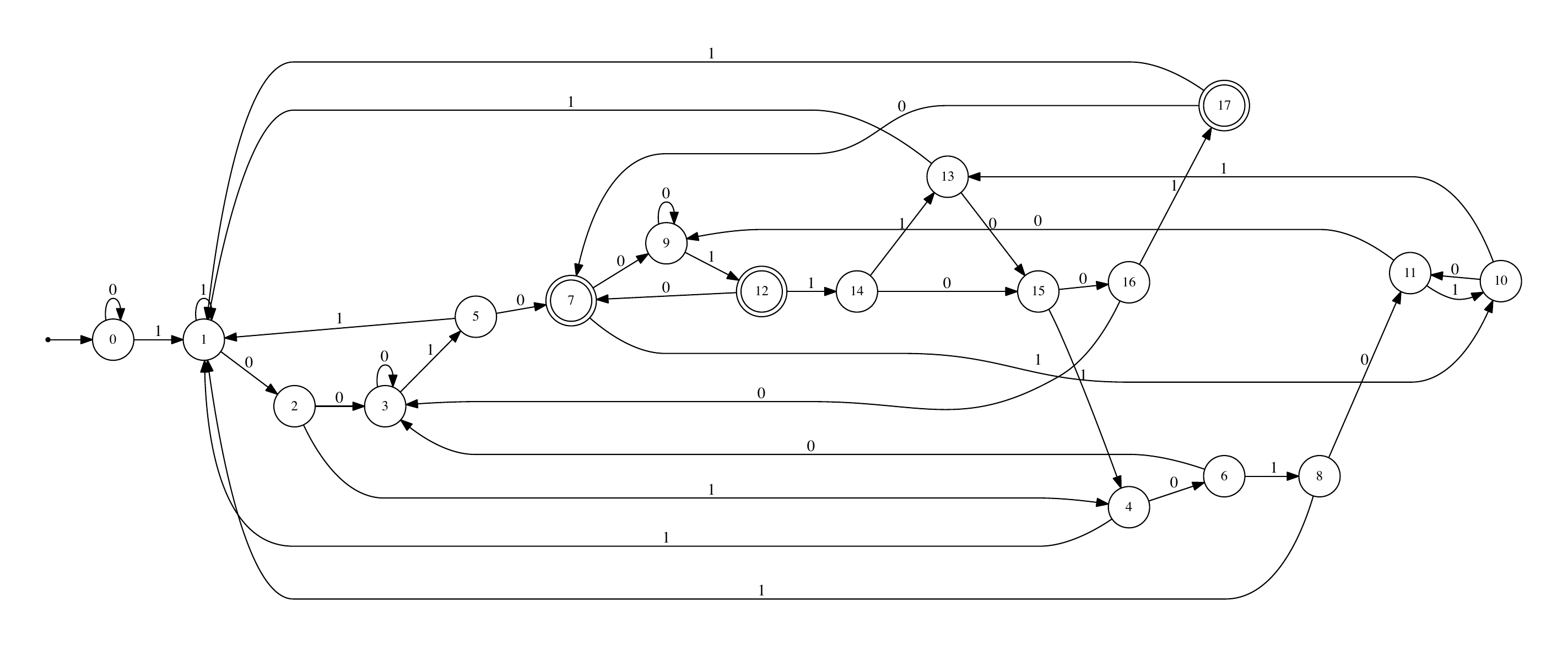}
\caption{Automaton accepting those lengths for which all factors of $\bf p$ are bordered.}
\label{fig1}
\end{figure}

 Since from above, all of the factors of $\bf p$ of length $2^k+2$ for $k \geq 4$ are bordered, this suggests finding all lengths with this property.  
\begin{proposition}
All of the length-$n$ factors of the regular paperfolding sequence $\bf p$ are bordered if
and only if $(n)_2$ is accepted by the automaton in Figure~\ref{fig1}.
\end{proposition}

\begin{proof}
We use the following {\tt Walnut} code:
\begin{verbatim}
def allbord "Ai Ep $pf_per(i,n,p)":
\end{verbatim}
\end{proof}

\section{Combinatorial analysis of Thue--Morse period sets}\label{sec:combin}

The appearance of the Fibonacci numbers in Theorem~\ref{thm:tm_pow2} strongly
suggests that there should be some combinatorial reason behind the formula
given in the theorem.  This section is devoted to a combinatorial
characterization of the border sets of the factors of ${\bf t}$ of lengths $2^n+1$ and $2^n$.

Throughout, $\Sigma=\{\md0,\md1\}$, and $\bt = \md{0110100110010110}\cdots$
is the Thue--Morse word.  For this section it is more convenient to use the following
definition of $\bt$: the word $\bt$ is the fixed point starting with $\md0$ of the
morphism $\mu:\md0\mapsto\md{01}$, $\md1\mapsto\md{10}$.  For a letter or
word $x$ we write $\co{x}$ for its complement (exchange of $\md0$ and
$\md1$).  Recall that $\bt$ is
\emph{overlap-free} \cite{Thue12,Berstel95}, hence in particular
\emph{cube-free}: it contains no factor of the form $aaa$ with
$a\in\Sigma$, and more generally no factor $xxx$ with $x$ nonempty.

All results below are stated in terms of
border sets; period sets are recovered via \eqref{eq:duality}.
Our main results are: Theorem~\ref{thm:odd-class} and Corollary~\ref{cor:odd-count},
which characterize and count, respectively, the border sets of the factors of $\bt$ of length $2^n+1$; and Theorem~\ref{thm:even-class} and Corollary~\ref{cor:main},
which do the same for length $2^n$.

\subsection{Preliminaries}\label{sec:prelim}

\begin{definition}
A finite set $J\subseteq\mathbb{Z}$ is \emph{sparse} if $|i-j|\ge 2$ for
all distinct $i,j\in J$.  For a sparse set
$J\subseteq\{0,1,2,\dots\}$ put
\[
\Kj \;=\; \{\, 2^j+1 \;:\; j\in J \,\}.
\]
\end{definition}

We will use the following standard facts about Fibonacci numbers:
\begin{fact}\label{fact:fib}
\leavevmode
\begin{enumerate}
\item[(i)] The number of sparse subsets of a set of $k\ge 0$ consecutive integers is $F_{k+2}$.
\item[(ii)] $F_1+F_2+\cdots+F_k = F_{k+2}-1$ for $k\ge 0$.
\end{enumerate}
\end{fact}

\begin{proof}
(i) Let $g(k)$ be the number in question; $g(0)=1$, $g(1)=2$.  For $k\geq 2$, a sparse
subset either omits the largest element ($g(k-1)$ choices) or contains it,
in which case it omits the second-largest ($g(k-2)$ choices); so
$g(k)=g(k-1)+g(k-2)$ and $g(k)=F_{k+2}$.  (ii) Induction.
\end{proof}

For a word $w$ of length $m\ge 4$ we record the length-$2$ prefix and
suffix in the \emph{decoration}
\[
\dec(w) \;=\; \bigl(\,w[0]w[1],\; w[m-2]\,w[m-1]\,\bigr),
\]
an ordered pair of length-$2$ words.  The \emph{decorated type} of $w$ is
the pair $\tau(w)=(\B(w),\dec(w))$.  The following three sets of decorations will be used in our classification:
\begin{align*}
\Us &= \{(\md{00},\md{01}),\,(\md{01},\md{11}),\,(\md{10},\md{00}),\,(\md{11},\md{10})\},\\
\Vs &= \{(\md{00},\md{10}),\,(\md{01},\md{00}),\,(\md{01},\md{10}),\,(\md{10},\md{01}),\,(\md{10},\md{11}),\,(\md{11},\md{01})\},\\
\Ws &= \{(\md{01},\md{01}),\,(\md{10},\md{10})\}.
\end{align*}
Note that each of $\Us,\Vs,\Ws$ is closed under complementation of both
components, and that $\Us\cup\Vs\cup\Ws$ consists of $12$ of the $16$
possible decorations; the four that do not occur are
$(\md{00},\md{00})$, $(\md{11},\md{11})$, $(\md{00},\md{11})$,
$(\md{11},\md{00})$.

\begin{lemma}\label{lem:comp}
If $w$ is a factor of $\bt$, then so is $\co{w}$.  Complementation
preserves border sets and complements decorations.
\end{lemma}

\begin{proof}
An easy induction gives $\mu^m(\co{x})=\co{\mu^m(x)}$ for all words $x$.
Every factor $w$ of $\bt$ occurs in the prefix $\mu^m(\md0)$ for some $m$;
since $\md1$ occurs in $\bt$, the word
$\mu^m(\md1)=\co{\mu^m(\md0)}$ is also a factor of $\bt$, and it contains
$\co{w}$.  The last two assertions are clear.
\end{proof}

\subsection{Synchronization and desubstitution}\label{sec:desub}

The next lemma is the standard synchronization property of $\bt$; we
include the short proof for completeness.

\begin{lemma}\label{lem:parity}
\leavevmode
\begin{enumerate}
\item[(a)] If $\bt[i]=\bt[i+1]$, then $i$ is odd.
\item[(b)] If $w$ is a factor of $\bt$ with $|w|\ge 4$, then all
occurrences of $w$ in $\bt$ begin at positions of the same parity.
\end{enumerate}
\end{lemma}

\begin{proof}
\leavevmode
\begin{itemize}
\item[(a)] This follows from the fact that $\bt$ is a concatenation
of the blocks $\md{01}$ and $\md{10}$.

\item[(b)] If $w[i]=w[i+1]$ for some $i$, the result follows from (a).
Otherwise, the letters of $w$ alternate, and since $|w|\ge 4$, $w$ contains $\md{0101}$
or $\md{1010}$.  Suppose $\md{0101}$ occurs at an odd position.
Then by (a), this occurrence of $\md{0101}$ is preceded by $\md{1}$ and
followed by $\md{0}$, which implies that $\bt$ contains the cube $\md{101010}$,
a contradiction.  Hence, an alternating factor of length $\ge 4$
occurs only at even positions.
\end{itemize}
\end{proof}

By Lemma~\ref{lem:parity}(b) we may call a factor $w$ with $|w|\ge 4$
\emph{even} or \emph{odd} according to the parity of (all of) its
occurrences.  Let $X_m$ denote the set of factors of $\bt$ of length $m$.

\begin{lemma}\label{lem:desub}
Let $N\ge 2$.  For $y,z\in X_{N+1}$, define
\begin{itemize}
\item $\delta(y) = \mu(y)[1..2N]$,
\item $\lambda(z) = \mu(z)[0..2N]$,
\item $\rho(z) = \mu(z)[1..2N{+}1]$.
\end{itemize}
Then:
\begin{enumerate}
\item[(a)] $u\mapsto\mu(u)$ is a bijection from $X_N$ onto the set of even
factors of length $2N$;
\item[(b)] $y\mapsto\delta(y)$ is a bijection from $X_{N+1}$ onto the set
of odd factors of length $2N$;
\item[(c)] $z\mapsto\lambda(z)$ is a bijection from $X_{N+1}$ onto the set
of even factors of length $2N+1$;
\item[(d)] $z\mapsto\rho(z)$ is a bijection from $X_{N+1}$ onto the set of
odd factors of length $2N+1$.
\end{enumerate}
% The images have the following coordinates ($0\le j$):
% \begin{align}
% w=\mu(u):\quad & w[2j]=u[j],\ \ w[2j+1]=\co{u[j]} \ (0\le j\le N-1);
% \label{eq:mu-coords}\\
% w=\delta(y):\quad & w[0]=\co{y[0]},\ \
% w[2j-1]=y[j],\ w[2j]=\co{y[j]}\ (1\le j\le N-1),\nonumber\\
% & w[2N-1]=y[N];\label{eq:delta-coords}\\
% w=\lambda(z):\quad & w[2j]=z[j]\ (0\le j\le N),\ \
% w[2j+1]=\co{z[j]}\ (0\le j\le N-1);\label{eq:lam-coords}\\
% w=\rho(z):\quad & w[2j]=\co{z[j]}\ (0\le j\le N),\ \
% w[2j+1]=z[j+1]\ (0\le j\le N-1).\label{eq:rho-coords}
% \end{align}
Furthermore, the decorations of the images are
\begin{equation}\label{eq:decos}
\begin{aligned}
\dec(\mu(u)) &= \bigl(u[0]\co{u[0]},\ u[N{-}1]\co{u[N{-}1]}\bigr), &
\dec(\delta(y)) &= \bigl(\co{y[0]}\,y[1],\ \co{y[N{-}1]}\,y[N]\bigr),\\
\dec(\lambda(z)) &= \bigl(z[0]\co{z[0]},\ \co{z[N{-}1]}\,z[N]\bigr), &
\dec(\rho(z)) &= \bigl(\co{z[0]}\,z[1],\ z[N]\co{z[N]}\bigr).
\end{aligned}
\end{equation}
\end{lemma}

\begin{proof}
This is clear from $\bt=\mu(\bt)$.
% If $u=\bt[i..i+N-1]$ then, since $\bt=\mu(\bt)$, we have
% $\mu(u)=\bt[2i..2i+2N-1]$, an even factor; conversely a factor
% $w$ occurring at an even position $2i$ with $|w|=2N$ equals
% $\mu(\bt[i..i+N-1])$, and $u$ is recovered from $w$ by
% \eqref{eq:mu-coords}.  This proves (a); note that ``even factor'' is
% well defined by Lemma~\ref{lem:parity} because $2N\ge 4$.

% For (b): if $y=\bt[i..i+N]$ then $\mu(y)=\bt[2i..2i+2N+1]$ and
% $\delta(y)=\bt[2i+1..2i+2N]$ is an odd factor of length $2N$.  Conversely,
% let $w=\bt[2i+1..2i+2N]$ be an odd factor and set $y=\bt[i..i+N]$; the
% coordinates \eqref{eq:delta-coords} hold, and they show that $y$ is
% recovered from $w$ (via $y[0]=\co{w[0]}$, $y[j]=w[2j-1]$ for $1\le j\le
% N-1$, $y[N]=w[2N-1]$), so the map is bijective.

% (c) and (d) are analogous: $\lambda(z)=\bt[2i..2i+2N]$ and
% $\rho(z)=\bt[2i+1..2i+2N+1]$ when $z=\bt[i..i+N]$, with coordinates
% \eqref{eq:lam-coords}, \eqref{eq:rho-coords}, from which $z$ is recovered.
% The decoration formulas \eqref{eq:decos} are immediate from the
% coordinates.
\end{proof}

\subsection{Transfer of borders under desubstitution}\label{sec:transfer}

We now compute the border set of each of the four images
$\mu(u),\delta(y),\lambda(z),\rho(z)$ in terms of the border set and a few
boundary letters of the preimage.

Borders are divided into two types:  ``aligned'' and ``misaligned''.
The first lemma handles the ``aligned'' borders; the second handles the ``misaligned'' ones, which
are restricted to at most two very short lengths.  We use \texttt{Walnut}
to establish both lemmas.

\begin{lemma}[aligned borders]\label{lem:aligned}
Let $N\ge 2$, $u\in X_N$, $y,z\in X_{N+1}$.
\begin{enumerate}
\item[(a)] For even $b$ with $2\le b\le 2N-2$:\quad
$b\in \B(\mu(u)) \iff b/2\in \B(u)$.  Thus
$\B(\mu(u))\cap 2\mathbb{Z} = 2\,\B(u)$.
\item[(b)] For even $b$ with $2\le b\le 2N-2$:\quad
$b\in \B(\delta(y)) \iff b/2+1\in \B(y)$.  Thus
$\B(\delta(y))\cap 2\mathbb{Z} = \{\,2(d-1) : d\in \B(y),\ d\ge 2\,\}$.
\item[(c)] For odd $b$ with $1\le b\le 2N-1$:\quad
$b\in \B(\lambda(z)) \iff (b+1)/2 \in \B(z)$, and the same for $\rho(z)$.
Thus
$\B(\lambda(z))\cap(2\mathbb{Z}{+}1) = \B(\rho(z))\cap(2\mathbb{Z}{+}1)
= \{\,2d-1 : d\in \B(z)\,\}$.
\end{enumerate}
\end{lemma}

\begin{proof}
We can verify the claims with the following \texttt{Walnut} commands:
\begin{verbatim}
def tm_bord "r>=1 & r<n & Aj j<r => T[i+j]=T[(i+n+j)-r]":
eval lem21a "An,i,c (n>=2 & c>=1 & c<n) =>
   ($tm_bord(2*i,2*n,2*c) <=> $tm_bord(i,n,c))":
eval lem21b "An,i,c (n>=2 & c>=1 & c<n) =>
   ($tm_bord(2*i+1,2*n,2*c) <=> $tm_bord(i,n+1,c+1))":
eval lem21c_lambda "An,i,d (n>=2 & d>=1 & d<=n) =>
   ($tm_bord(2*i,2*n+1,2*d-1) <=> $tm_bord(i,n+1,d))":
eval lem21c_rho "An,i,d (n>=2 & d>=1 & d<=n) =>
   ($tm_bord(2*i+1,2*n+1,2*d-1) <=> $tm_bord(i,n+1,d))":
\end{verbatim}
The predicates all return \texttt{TRUE}, confirming the claim.
\end{proof}

\begin{lemma}[misaligned borders]\label{lem:misaligned}
Let $N\ge 4$, $u\in X_N$, $y,z\in X_{N+1}$, and let $a$ denote a letter.
\begin{enumerate}
\item[(a)] $\B(\mu(u))\cap(2\mathbb{Z}{+}1)\subseteq\{1,3\}$.  Moreover
\[
1\in\B(\mu(u)) \iff 1\notin\B(u), \qquad\quad
3\in\B(\mu(u)) \iff u\in a a\,\Sigma^*\,\co a\,\co a .
\]
\item[(b)] $\B(\delta(y))\cap(2\mathbb{Z}{+}1)\subseteq\{1,3\}$.  Moreover
\[
1\in\B(\delta(y)) \iff 1\notin\B(y), \qquad\quad
3\in\B(\delta(y)) \iff y\in a a\,\Sigma^*\,\co a\,\co a .
\]
\item[(c)] $\B(\lambda(z))\cap 2\mathbb{Z}\subseteq\{2\}$, and\quad
$2\in\B(\lambda(z)) \iff z\in a\,\Sigma^*\,\co a\,\co a$.
\item[(d)] $\B(\rho(z))\cap 2\mathbb{Z}\subseteq\{2\}$, and\quad
$2\in\B(\rho(z)) \iff z\in a a\,\Sigma^*\,\co a$.
\end{enumerate}
% (Here $u\in aa\,\Sigma^*\,\co a\co a$ means: $u$ begins with $aa$ and ends
% with $\co a\co a$, for one and the same letter $a$; similarly in the other
% cases.)
\end{lemma}

\begin{proof}
We can verify the claims with the following \texttt{Walnut} commands:
\begin{verbatim}
def tm_bord "r>=1 & r<n & Aj j<r => T[i+j]=T[(i+n+j)-r]":
def tm_sp   "T[i]=T[i+1] & T[i+n-2]=T[i+n-1] & T[i]!=T[i+n-1]":
def tm_sp_r "T[i+n-2]=T[i+n-1] & T[i]!=T[i+n-1]":
def tm_sp_l "T[i]=T[i+1] & T[i]!=T[i+n-1]":
eval lem22a_odd "An,i,c (n>=4 & $tm_bord(2*i,2*n,2*c+1)) => c<=1":
eval lem22a_1 "An,i n>=4 => ($tm_bord(2*i,2*n,1) <=> ~$tm_bord(i,n,1))":
eval lem22a_3 "An,i n>=4 => ($tm_bord(2*i,2*n,3) <=> $tm_sp(i,n))":
eval lem22b_odd "An,i,c (n>=4 & $tm_bord(2*i+1,2*n,2*c+1)) => c<=1":
eval lem22b_1 "An,i n>=4 => ($tm_bord(2*i+1,2*n,1) <=> ~$tm_bord(i,n+1,1))":
eval lem22b_3 "An,i n>=4 => ($tm_bord(2*i+1,2*n,3) <=> $tm_sp(i,n+1))":
eval lem22c_even "An,i,c (n>=4 & c>=1 & $tm_bord(2*i,2*n+1,2*c)) => c=1":
eval lem22c_2 "An,i n>=4 => ($tm_bord(2*i,2*n+1,2) <=> $tm_sp_r(i,n+1))":
eval lem22d_even "An,i,c (n>=4 & c>=1 & $tm_bord(2*i+1,2*n+1,2*c)) => c=1":
eval lem22d_2 "An,i n>=4 => ($tm_bord(2*i+1,2*n+1,2) <=> $tm_sp_l(i,n+1))":
\end{verbatim}
The predicates all return \texttt{TRUE}, confirming the claim.
\end{proof}

Combining Lemmas~\ref{lem:aligned} and~\ref{lem:misaligned} we obtain, for
$N\ge 4$, the complete \emph{transfer rules}
\begin{align}
\B(\mu(u)) &= 2\,\B(u)\;\cup\;\{1 : 1\notin\B(u)\}\;\cup\;
\{3 : u\in aa\Sigma^*\co a\co a\},\label{eq:Tmu}\\
\B(\delta(y)) &= \{2(d{-}1): d\in\B(y),\,d\ge2\}\;\cup\;\{1 :
1\notin\B(y)\}\;\cup\;\{3 : y\in aa\Sigma^*\co a\co a\},\label{eq:Tdelta}\\
\B(\lambda(z)) &= \{2d{-}1 : d\in\B(z)\}\;\cup\;\{2 : z\in
a\Sigma^*\co a\co a\},\label{eq:Tlam}\\
\B(\rho(z)) &= \{2d{-}1 : d\in\B(z)\}\;\cup\;\{2 : z\in
aa\Sigma^*\co a\},\label{eq:Trho}
\end{align}
where $\{c:\Phi\}$ denotes $\{c\}$ if the condition $\Phi$ holds and
$\emptyset$ otherwise.  Note that every condition appearing on the right
is determined by the decorated type $\tau$ of the preimage: membership of
$1$ in a border set is visible in the border set itself, and the
conditions ``$\in aa\Sigma^*\co a\co a$,'' etc., are visible in the
decoration.

\subsection{Factors of length $2^n+1$}\label{sec:odd}

\begin{definition}
For $n\ge 3$ let $\Ts_n$ denote the set of decorated types
$\tau(z)=(\B(z),\dec(z))$ of factors $z$ of $\bt$ of length $2^n+1$, and
let
\[
\Ts_n^{\ast} \;=\;
\{\emptyset\}\times\Us
\;\cup\;
\{\{1\}\}\times\Vs
\;\cup\;
\bigcup_{\substack{J\subseteq\{0,\dots,n-2\}\\ J\ \text{sparse},\
J\ne\emptyset,\ 0\in J}} \{\Kj\}\times\Ws
\;\cup\;
\bigcup_{\substack{J\subseteq\{0,\dots,n-2\}\\ J\ \text{sparse},\
J\ne\emptyset,\ 0\notin J}} \{\Kj\}\times\Us .
\]
\end{definition}

We will prove that $\Ts_n=\Ts_n^{\ast}$, for all $n\ge 3$,
by induction on $n$.

\begin{proposition}[base case]\label{prop:odd-base}
$\Ts_3=\Ts_3^{\ast}$.  Explicitly, the border sets
occurring are $\emptyset$, $\{1\}$, $\{2\}=K_{\{0\}}$, and
$\{3\}=K_{\{1\}}$, with decoration sets $\Us$, $\Vs$, $\Ws$, and $\Us$
respectively.
\end{proposition}

\begin{proof}
This is a finite verification (see Table~\ref{tab:len9}).  For
$n=3$ the sparse nonempty subsets of $\{0,1\}$ are $J=\{0\}$ and $J=\{1\}$.
In Table~\ref{tab:len9}, the decorations $\dec(z)$ are read off the first
two and last two letters of each word; grouping the rows by border set
yields exactly the decoration sets claimed:
\[
\begin{array}{ll}
\B=\emptyset: & \dec\in\{(\md{00},\md{01}),(\md{01},\md{11}),
(\md{10},\md{00}),(\md{11},\md{10})\}=\Us,\\[2pt]
\B=\{1\}: & \dec\in\Vs \text{ (all six)},\\[2pt]
\B=\{2\}: & \dec\in\{(\md{01},\md{01}),(\md{10},\md{10})\}=\Ws,\\[2pt]
\B=\{3\}: & \dec\in\Us .
\end{array}
\]

\begin{table}[htb]
\centering
\begin{tabular}{l l @{\qquad} l l}
\hline
$z$ & $\B(z)$ & $z$ & $\B(z)$\\
\hline
\texttt{001011001} & $\{3\}$ & \texttt{001011010} & $\{1\}$ \\
\texttt{001100101} & $\emptyset$ & \texttt{001101001} & $\{3\}$ \\
\texttt{010010110} & $\{1\}$ & \texttt{010011001} & $\{2\}$ \\
\texttt{010110011} & $\emptyset$ & \texttt{010110100} & $\{1\}$ \\
\texttt{011001011} & $\{3\}$ & \texttt{011001101} & $\{2\}$ \\
\texttt{011010010} & $\{1\}$ & \texttt{011010011} & $\{3\}$ \\
\texttt{100101100} & $\{3\}$ & \texttt{100101101} & $\{1\}$ \\
\texttt{100110010} & $\{2\}$ & \texttt{100110100} & $\{3\}$ \\
\texttt{101001011} & $\{1\}$ & \texttt{101001100} & $\emptyset$ \\
\texttt{101100110} & $\{2\}$ & \texttt{101101001} & $\{1\}$ \\
\texttt{110010110} & $\{3\}$ & \texttt{110011010} & $\emptyset$ \\
\texttt{110100101} & $\{1\}$ & \texttt{110100110} & $\{3\}$ \\
\hline
\end{tabular}
\caption{The $24$ factors of $\bt$ of length $9$ with their border
sets.}\label{tab:len9}
\end{table}
\end{proof}

\begin{theorem}\label{thm:odd-class}
$\Ts_n=\Ts_n^{\ast}$ for all $n\ge 3$.
\end{theorem}

\begin{proof}
The proof is by induction on $n$; the base case, $n=3$, is Proposition~\ref{prop:odd-base}.
Assume $\Ts_n=\Ts_n^{\ast}$ and let $N=2^n$, so that $N\ge 8$.  By
Lemma~\ref{lem:desub}(c),(d), every factor of length $2^{n+1}+1=2N+1$ is
$\lambda(z)$ or $\rho(z)$ for a unique $z\in X_{N+1}$, and conversely
images of every $z\in X_{N+1}$ under $\lambda$ and $\rho$ are factors.  Hence
\[
\Ts_{n+1} \;=\; \{\tau(\lambda(z)) : z\in X_{N+1}\}\ \cup\
\{\tau(\rho(z)) : z\in X_{N+1}\},
\]
and by \eqref{eq:Tlam}, \eqref{eq:Trho} and \eqref{eq:decos},
$\tau(\lambda(z))$ and $\tau(\rho(z))$ depend only on $\tau(z)$.
Concretely, writing $\dec(z)=(x_0x_1,\,x_2x_3)$, we have:
\begin{equation}\label{eq:type-maps}
\begin{aligned}
\tau(\lambda(z)) &= \Bigl(\{2d{-}1:d\in\B(z)\}\cup\{2 :
x_2=x_3=\co{x_0}\},\ \ (x_0\co{x_0},\,\co{x_2}\,x_3)\Bigr),\\
\tau(\rho(z)) &= \Bigl(\{2d{-}1:d\in\B(z)\}\cup\{2 : x_0=x_1
\text{ and } x_3=\co{x_0}\},\ \ (\co{x_0}\,x_1,\,x_3\co{x_3})\Bigr).
\end{aligned}
\end{equation}
Observe that the map $d\mapsto 2d-1$ sends $1\mapsto 1$ and
$2^j+1\mapsto 2^{j+1}+1$, so $\{2d-1: d\in\{1\}\}=\{1\}$ and
$\{2d-1:d\in \Kj\}=K_{J+1}$; and adjoining $2=2^0+1$ turns $\emptyset$
into $K_{\{0\}}$ and $K_{J+1}$ into $K_{\{0\}\cup(J+1)}$.

We now evaluate \eqref{eq:type-maps} on every member of $\Ts_n^{\ast}$.
By Lemma~\ref{lem:comp}, it suffices
to treat one representative from each complement pair of decorations;
Table~\ref{tab:step} lists the results (each row is a direct evaluation of
\eqref{eq:type-maps}).

\begin{table}[ht]
\centering
\begin{tabular}{lll}
\hline
type of $z$ (level $n$) & $\tau(\lambda(z))$ & $\tau(\rho(z))$\\
\hline
$(\emptyset;\ \md{00},\md{01})$ & $(\emptyset;\ \md{01},\md{11})$ &
$(K_{\{0\}};\ \md{10},\md{10})$\\
$(\emptyset;\ \md{01},\md{11})$ & $(K_{\{0\}};\ \md{01},\md{01})$ &
$(\emptyset;\ \md{11},\md{10})$\\
$(\{1\};\ \md{00},\md{10})$ & $(\{1\};\ \md{01},\md{00})$ &
$(\{1\};\ \md{10},\md{01})$\\
$(\{1\};\ \md{01},\md{00})$ & $(\{1\};\ \md{01},\md{10})$ &
$(\{1\};\ \md{11},\md{01})$\\
$(\{1\};\ \md{01},\md{10})$ & $(\{1\};\ \md{01},\md{00})$ &
$(\{1\};\ \md{11},\md{01})$\\
$(\Kj,\,0\in J;\ \md{01},\md{01})$ & $(K_{J+1};\ \md{01},\md{11})$ &
$(K_{J+1};\ \md{11},\md{10})$\\
$(\Kj,\,0\notin J;\ \md{00},\md{01})$ & $(K_{J+1};\ \md{01},\md{11})$ &
$(K_{\{0\}\cup(J+1)};\ \md{10},\md{10})$\\
$(\Kj,\,0\notin J;\ \md{01},\md{11})$ & $(K_{\{0\}\cup(J+1)};\
\md{01},\md{01})$ & $(K_{J+1};\ \md{11},\md{10})$\\
\hline
\end{tabular}
\caption{The inductive step of Theorem~\ref{thm:odd-class}.  Each row is
obtained by evaluating \eqref{eq:type-maps}; complementary decorations map
to complementary rows.}\label{tab:step}
\end{table}

There are three points that must be checked for each row.  (i)
\emph{The extra border $2$ appears exactly where indicated.}  For the
class $(\{1\};\Vs)$: since $1\in\B(z)$ means $x_0=x_3$,
both criteria in \eqref{eq:type-maps} fail, so $2$ is never adjoined and $\{1\}\mapsto\{1\}$.  For
the class $(\Kj,0\in J;\Ws)$: for $(\md{01},\md{01})$, the
$\lambda$-criterion fails since $x_2=\md0\ne\md1=\co{x_0}$ and the
$\rho$-criterion fails since $x_0\ne x_1$; so $2$ is never adjoined (this is consist with sparseness, since $K_{\{0\}\cup(J+1)}$ with
$1\in J+1$ would not be of the form $K_{J'}$ with $J'$ sparse).  For the
decorations $\Us$ (rows $1$--$2$ and $7$--$8$): $(\md{00},\md{01})$
satisfies the $\rho$-criterion ($x_0=x_1=\md0$, $x_3=\md1=\co{x_0}$) but
not the $\lambda$-criterion ($x_2=\md0\ne\co{x_0}$); $(\md{01},\md{11})$
satisfies the $\lambda$-criterion ($x_2=x_3=\md1=\co{x_0}$) but not the
$\rho$-criterion ($x_0\ne x_1$).  (ii) \emph{The image decorations are as
listed}: direct evaluation of \eqref{eq:type-maps}.  (iii) \emph{The
image border sets are as listed}: by the observation on $d\mapsto 2d-1$
above.

It remains to verify that the two rightmost columns of
Table~\ref{tab:step}, together with their complements, give exactly
$\Ts_{n+1}^{\ast}$.

\medskip

\emph{Images lie in $\Ts_{n+1}^{\ast}$.}  The border sets produced are
$\emptyset$, $\{1\}$, $K_{J+1}$, $K_{\{0\}\cup(J+1)}$ and $K_{\{0\}}$,
with $J\subseteq\{0,\dots,n-2\}$ sparse and nonempty and, in the rows
where $\{0\}$ is adjoined, $0\notin J$.  All of these are of the form
$K_{J'}$ with $J'\subseteq\{0,\dots,n-1\}$ sparse: indeed $J+1$ is sparse,
and $\{0\}\cup(J+1)$ is sparse because $0\notin J$ implies
$\min(J+1)\ge 2$.  The associated decorations match the definition of
$\Ts_{n+1}^{\ast}$: sets with $0\in J'$ have decorations
$(\md{01},\md{01})$ or $(\md{10},\md{10})$, i.e., decorations in $\Ws$;
sets with $0\notin J'$, as well as $\emptyset$, have decorations in
$\Us$; and $\{1\}$ has decorations in $\Vs$.

\medskip

\emph{Every member of $\Ts_{n+1}^{\ast}$ is an image.}
For $(\emptyset;\Us)$: rows $1$--$2$ produce $(\emptyset;\md{01},\md{11})$
and $(\emptyset;\md{11},\md{10})$, and their complements produce
$(\emptyset;\md{10},\md{00})$ and $(\emptyset;\md{00},\md{01})$; that is
all of $\Us$.  For $(\{1\};\Vs)$: rows $3$--$5$ and their complements
produce, under $\lambda$, the decorations
$(\md{01},\md{00}),(\md{01},\md{10})$ and their complements
$(\md{10},\md{11}),(\md{10},\md{01})$, and, under $\rho$, the decorations
$(\md{10},\md{01}),(\md{11},\md{01})$ and their complements
$(\md{01},\md{10}),(\md{00},\md{10})$; the union is all of $\Vs$.  Now
let $J'\subseteq\{0,\dots,n-1\}$ be sparse and nonempty.  If $0\in J'$,
write $J'=\{0\}\cup R$, where
$R\subseteq\{2,\dots,n-1\}$.  If $R=\emptyset$, then $J'=\{0\}$ and
$(K_{\{0\}};\Ws)$ is produced by rows $1$--$2$ and their complements.  If
$R\ne\emptyset$, put $J=R-1$, a sparse nonempty subset of
$\{1,\dots,n-2\}$ with $0\notin J$; rows $7$--$8$ and their complements
produce $(K_{\{0\}\cup(J+1)};\dec)=(K_{J'};\dec)$ for both
$\dec\in\Ws$.  If $0\notin J'$, put $J=J'-1$, a sparse nonempty subset of
$\{0,\dots,n-2\}$.  If $0\in J$, row $6$ and its complement produce
$(K_{J+1};\dec)=(K_{J'};\dec)$ for
$\dec\in\{(\md{01},\md{11}),(\md{11},\md{10}),(\md{10},\md{00}),
(\md{00},\md{01})\}=\Us$.  If $0\notin J$, the images in
rows $7$--$8$ that do not adjoin $\{0\}$ and their complements produce $(K_{J'};\dec)$ for the same
four decorations.  This produces all of $\Ts_{n+1}^{\ast}$ and completes the
induction.
\end{proof}

\begin{corollary}\label{cor:odd-count}
For $n\ge 3$, the border sets of factors of $\bt$ of length $2^n+1$ are
exactly $\emptyset$, $\{1\}$, and $\Kj$ for nonempty sparse
$J\subseteq\{0,\dots,n-2\}$; hence
\[
\rho^{\ps}_{\bt}(2^n+1)\;=\;2+(F_{n+1}-1)\;=\;F_{n+1}+1 .
\]
\end{corollary}

\begin{proof}
Immediate from Theorem~\ref{thm:odd-class} and Fact~\ref{fact:fib}(i)
applied to the set $\{0,\dots,n-2\}$, 
which thus has $F_{n+1}$ sparse subsets.
\end{proof}

\subsection{Factors of length $2^n$}\label{sec:even}

For $k\ge 2$ let $\Ss_k$ denote the set of border sets of factors of $\bt$
of length $2^k$, and $\Ts_k'$ the set of border sets of factors of length
$2^k+1$ (thus, by Theorem~\ref{thm:odd-class},
$\Ts_k'=\{\emptyset,\{1\}\}\cup\{\Kj\}$ for $k\ge 3$).  For any
finite set $A$ of positive integers, define
\[
\even(A) \;=\; 2A\;\cup\;\{1 : 1\notin A\},
\qquad\qquad
\odd(A) \;=\; \{\,2(d-1) : d\in A,\ d\ge 2\,\}\;\cup\;\{1 : 1\notin A\},
\]
so that $\odd(\emptyset)=\{1\}$, $\odd(\{1\})=\emptyset$, and
$\odd(\Kj)=\{2^{\,j+1}:j\in J\}\cup\{1\}$.

\begin{proposition}\label{prop:recursion}
For every $n\ge 5$,
\[
\Ss_n \;=\; \even[\Ss_{n-1}]\ \cup\ \odd[\Ts_{n-1}']\ \cup\
\bigl\{\{1,3\}\bigr\}.
\]
\end{proposition}

\begin{proof}
Let $N=2^{n-1}\ge 16$.  By Lemma~\ref{lem:desub}(a),(b), every factor $w$
of length $2^n=2N$ is either $\mu(u)$ for a unique $u\in X_N$ or
$\delta(y)$ for a unique $y\in X_{N+1}$, and conversely all such images
are factors.  Call a word \emph{special} if it is of the form
$aa\,\Sigma^*\,\co a\co a$ for some letter $a$; equivalently, a word is special if its
decoration is $(\md{00},\md{11})$ or $(\md{11},\md{00})$.  By
\eqref{eq:Tmu} and \eqref{eq:Tdelta},
\[
\B(\mu(u))=\even(\B(u))\cup\{3:u\ \text{special}\},
\qquad
\B(\delta(y))=\odd(\B(y))\cup\{3:y\ \text{special}\}.
\]

\emph{No $y\in X_{N+1}$ is special:} by Theorem~\ref{thm:odd-class}, every decoration of a factor of length $2^{n-1}+1$ is
in $\Us\cup\Vs\cup\Ws$, which does not contain $(\md{00},\md{11})$ or
$(\md{11},\md{00})$.  Hence the $\delta$-images contribute exactly
$\odd[\Ts_{n-1}']$ (every $B\in\Ts_{n-1}'$ being realized by some,
necessarily non-special, $y$).

\medskip

\emph{Special $u\in X_N$ exist, and every special $u$ has
$\B(u)=\emptyset$:}  a special $u$ begins with $aa$, so by
Lemma~\ref{lem:parity}(a) it is an odd factor, and by
Lemma~\ref{lem:desub}(b) we may write $u=\delta(\tilde y)$ with
$\tilde y\in X_{M+1}$, $M=2^{\,n-2}$.  By \eqref{eq:decos},
$\dec(u)=(\co{\tilde y[0]}\,\tilde y[1],\ \co{\tilde y[M-1]}\,\tilde
y[M])$; so $\dec(u)=(\md{00},\md{11})$ forces
$\dec(\tilde y)=(\md{10},\md{01})$, and $\dec(u)=(\md{11},\md{00})$
forces $\dec(\tilde y)=(\md{01},\md{10})$.  By
Theorem~\ref{thm:odd-class}, the decorations
$(\md{10},\md{01})$ and $(\md{01},\md{10})$ occur only in the class with
border set $\{1\}$ (they appear in $\Vs$ but not in $\Us$ or $\Ws$).  Hence
$\B(\tilde y)=\{1\}$ and, by \eqref{eq:Tdelta} (with no border $3$, since
$\dec(\tilde y)\notin\{(\md{00},\md{11}),(\md{11},\md{00})\}$),
$\B(u)=\odd(\{1\})=\emptyset$.  Conversely, Theorem~\ref{thm:odd-class}
implies that there is a factor $\tilde y\in X_{M+1}$ of type
$(\{1\};(\md{10},\md{01}))$, and hence $u=\delta(\tilde y)$ is special with
$\B(u)=\emptyset$.  Thus the $\mu$-images of special $u$ contribute exactly the
single border set $\even(\emptyset)\cup\{3\}=\{1,3\}$.

\medskip

\emph{Every $A\in\Ss_{n-1}$ is realized by a non-special $u$:} if
$A\ne\emptyset$ this holds for every realization, by the previous
paragraph.  For $A=\emptyset$, take $\tilde y\in X_{M+1}$ of type
$(\{1\};(\md{00},\md{10}))$ (which exists by
Theorem~\ref{thm:odd-class}); then $u=\delta(\tilde y)$ has
$\B(u)=\odd(\{1\})=\emptyset$ and
$\dec(u)=(\md{10},\md{00})$, which is not special.  Hence the
$\mu$-images of  non-special $u$ contribute exactly $\even[\Ss_{n-1}]$, and the proposition
follows.
\end{proof}

\begin{definition}
For $a\ge 0$ let
\[
C_a \;=\; \{\, j \;:\; 1\le j\le a,\ j\equiv \modd{a} {2} \,\},
\]
so that $C_0=\emptyset$, $C_1=\{1\}$, $C_2=\{2\}$, $C_3=\{1,3\}$,
$C_4=\{2,4\}$, etc.  For $a\ge 0$ and a finite set
$M\subseteq\{a+1,a+2,\dots\}$ define
\[
Q(a,M) \;=\; \{\,2^j : j\in C_a\cup M\,\}\;\cup\;
\begin{cases} \{1\}, & \text{if $a$ is even;}\\ \emptyset, & \text{if $a$ is
odd,}\end{cases}
\]
and
\[
L_a \;=\; Q(a,\emptyset)\cup\{3\cdot 2^a\}\;\text{ (the {\it lineage} sets)}.
\]
Finally, for $n\ge 4$ put $A_n=\{0,1,\dots,n-5\}\cup\{n-3\}$, a set of
$n-3$ integers.
\end{definition}

For example, $L_0=\{1,3\}$, $L_1=\{2,6\}$, $L_2=\{1,4,12\}$,
$L_3=\{2,8,24\}$, and $Q(0,\{1,3\})=\{1,2,8\}$, $Q(2,\{3\})=\{1,4,8\}$,
$Q(5,\emptyset)=\{2,8,32\}$.

\begin{theorem}\label{thm:even-class}
For every $n\ge 4$,
\[
\Ss_n \;=\; \{\emptyset\}\ \cup\ \{L_a : a\in A_n\}\ \cup\ \Qs_n,
\]
where
\[
\Qs_n=\bigl\{\,Q(a,M) : 0\le a\le n-1,\ M\ \text{sparse},\
M\subseteq\{a{+}1,\dots,n{-}2\}\,\bigr\}.
\]
\end{theorem}

\begin{proof}
The proof is by induction on $n$.  The base case $n=4$ is a finite verification: the $46$ factors of $\bt$ of length $16$ and their
border sets are listed in Table~\ref{tab:len16}, which shows that
$$\Ss_4=\bigl\{\emptyset,\ \{1\},\ \{1,2\},\ \{1,4\},\ \{2\},\ \{2,4\},\
\{2,6\},\ \{2,8\}\bigr\}.$$

\begin{table}[htb]
\centering
\small
\begin{tabular}{l l @{\qquad} l l}
\hline
$w$ & $\B(w)$ & $w$ & $\B(w)$\\
\hline
\texttt{0011010010110100} & $\{1,2\}$ & \texttt{0011010011001011} & $\emptyset$ \\
\texttt{0011001011010010} & $\{1\}$ & \texttt{0011001011001101} & $\emptyset$ \\
\texttt{0010110100101100} & $\{1,2\}$ & \texttt{0010110100110010} & $\{1,4\}$ \\
\texttt{0010110011010010} & $\{1,4\}$ & \texttt{0010110011010011} & $\emptyset$ \\
\texttt{0101101001011001} & $\{2\}$ & \texttt{0101101001100101} & $\{2,4\}$ \\
\texttt{0101100110100101} & $\{2,4\}$ & \texttt{0101100110100110} & $\{1\}$ \\
\texttt{0100101100110100} & $\{1,4\}$ & \texttt{0100101101001100} & $\{1\}$ \\
\texttt{0100110010110100} & $\{1,4\}$ & \texttt{0100110010110011} & $\emptyset$ \\
\texttt{0110011010010110} & $\{1,4\}$ & \texttt{0110011010011001} & $\{2,6\}$ \\
\texttt{0110010110100101} & $\{2\}$ & \texttt{0110010110011010} & $\{1\}$ \\
\texttt{0110100101100110} & $\{1,4\}$ & \texttt{0110100101101001} & $\{2,8\}$ \\
\texttt{0110100110010110} & $\{1,4\}$ & \texttt{1100110100101101} & $\{1\}$ \\
\texttt{1100110100110010} & $\emptyset$ & \texttt{1100101101001011} & $\{1,2\}$ \\
\texttt{1100101100110100} & $\emptyset$ & \texttt{1101001011001101} & $\{1,4\}$ \\
\texttt{1101001011010011} & $\{1,2\}$ & \texttt{1101001100101101} & $\{1,4\}$ \\
\texttt{1101001100101100} & $\emptyset$ & \texttt{1011010010110011} & $\{1\}$ \\
\texttt{1011010011001011} & $\{1,4\}$ & \texttt{1011001101001011} & $\{1,4\}$ \\
\texttt{1011001101001100} & $\emptyset$ & \texttt{1010010110011010} & $\{2,4\}$ \\
\texttt{1010010110100110} & $\{2\}$ & \texttt{1010011001011010} & $\{2,4\}$ \\
\texttt{1010011001011001} & $\{1\}$ & \texttt{1001101001011010} & $\{2\}$ \\
\texttt{1001101001100101} & $\{1\}$ & \texttt{1001100101101001} & $\{1,4\}$ \\
\texttt{1001100101100110} & $\{2,6\}$ & \texttt{1001011010010110} & $\{2,8\}$ \\
\texttt{1001011010011001} & $\{1,4\}$ & \texttt{1001011001101001} & $\{1,4\}$ \\
\hline
\end{tabular}
\caption{The $46$ factors of $\bt$ of length $16$ with their border sets.
The border sets occurring are exactly
$\emptyset,\{1\},\{1,2\},\{1,4\},\{2\},\{2,4\},\{2,6\},\{2,8\}$.}
\label{tab:len16}
\end{table}

When $n=4$ we have $A_4=\{1\}$, so the lineage
contributes $L_1=\{2,6\}$ only, and the admissible pairs $(a,M)$ with
$0\le a\le 3$, $M$ sparse, $M\subseteq\{a+1,2\}$ yield
\begin{align*}
&Q(0,\emptyset)=\{1\},\ Q(0,\{1\})=\{1,2\},\ Q(0,\{2\})=\{1,4\},\
Q(1,\emptyset)=\{2\},\\
&Q(1,\{2\})=\{2,4\},\ Q(2,\emptyset)=\{1,4\},\
Q(3,\emptyset)=\{2,8\},
\end{align*}
which as a collection of sets equals
$\{\{1\},\{1,2\},\{1,4\},\{2\},\{2,4\},\{2,8\}\}$.  This verifies
the claim for the base case $n=4$.

Now assume the statement for $n-1\ge 4$ and apply
Proposition~\ref{prop:recursion}.  We first state an elementary identity:
for every $a\ge 0$,
\begin{equation}\label{eq:Cident}
(C_a+1)\ \cup\ \{1 : a\ \text{even}\} \;=\; C_{a+1}.
\end{equation}
Indeed, if $a$ is even then $C_a+1=\{3,5,\dots,a+1\}$ and adjoining $1$
gives $\{1,3,\dots,a+1\}=C_{a+1}$; if $a$ is odd then
$C_a+1=\{2,4,\dots,a+1\}=C_{a+1}$ and nothing is adjoined.

From \eqref{eq:Cident} and the definitions we get, for all admissible
parameters,
\begin{equation}\label{eq:EQimages}
\even\bigl(Q(a,M)\bigr)=Q(a{+}1,\,M{+}1),
\qquad
\even(L_a)=L_{a+1},
\qquad
\even(\emptyset)=\{1\}=Q(0,\emptyset).
\end{equation}
Also, directly from the definition of $\odd$,
\begin{equation}\label{eq:Oimages}
\odd(\emptyset)=Q(0,\emptyset),\qquad
\odd(\{1\})=\emptyset,\qquad
\odd(\Kj)=\{1\}\cup\{2^{\,j+1}:j\in J\}=Q(0,\,J{+}1).
\end{equation}

Now we compute the right-hand side of Proposition~\ref{prop:recursion}.  By
the induction hypothesis and \eqref{eq:EQimages},
\begin{multline*}
\even[\Ss_{n-1}]
=\{Q(0,\emptyset)\}\ \cup\ \{L_{a+1}:a\in A_{n-1}\}\\
\cup\ \bigl\{Q(a{+}1,M{+}1): 0\le a\le n-2,\ M\ \text{sparse}\subseteq
\{a{+}1,\dots,n{-}3\}\bigr\},
\end{multline*}
and by Theorem~\ref{thm:odd-class} and \eqref{eq:Oimages},
\[
\odd[\Ts_{n-1}']
=\{Q(0,\emptyset)\}\ \cup\ \{\emptyset\}\ \cup\
\bigl\{Q(0,J{+}1): J\ \text{sparse nonempty}\subseteq\{0,\dots,n{-}3\}
\bigr\}.
\]
Finally $\{1,3\}=L_0$.  Taking the union:
\begin{itemize}
\item the lineage sets obtained are $L_{a'}$ for
$a'\in (A_{n-1}+1)\cup\{0\}$ and we verify that $(A_{n-1}+1)\cup\{0\}=A_n$,
as required.
\item the sets $Q(a',M')$ obtained have the following parameters:
  \begin{itemize}
  \item $a'\ge 1$ and $M'$ sparse $\subseteq\{a'+1,\dots,n-2\}$,
  \item $a'=0$ and $M'$ sparse $\subseteq\{1,\dots,n-2\}$.
  \end{itemize}
Together these are exactly the sets
$Q(a',M')$ with $0\le a'\le n-1$ and $M'$ sparse
$\subseteq\{a'+1,\dots,n-2\}$, i.e., $\Qs_n$.
\item the set $\emptyset$ is obtained from $\odd(\{1\})$.
\end{itemize}
Hence $\Ss_n=\{\emptyset\}\cup\{L_a:a\in A_n\}\cup\Qs_n$, completing the
induction.
\end{proof}

\subsection{Counting border set of factors of length $2^n$}\label{sec:count}

It remains to count the collection in Theorem~\ref{thm:even-class}.
However, distinct parameters can specify the same set
$Q(a,M)$ (e.g.\ $Q(2,\emptyset)=Q(0,\{2\})$), so we first normalize the
parametrization.

Fix $n\ge 4$.  Call a pair $(a,M)$ \emph{admissible} if $0\le a\le n-1$
and $M$ is a sparse subset of $\{a+1,\dots,n-2\}$; thus
$\Qs_n=\{Q(a,M):(a,M)\ \text{admissible}\}$.  Call an admissible pair
\emph{reducible} if $a\ge 2$, $a\le n-2$, and $a+1\notin M$; in that case
$(a-2,\{a\}\cup M)$ is again admissible, and since
$C_a=C_{a-2}\cup\{a\}$ we have
\[
Q(a,M)\;=\;Q(a-2,\ \{a\}\cup M).
\]
Every admissible pair therefore reduces, in finitely many steps, to an
\emph{irreducible} admissible pair representing the same set.  The
irreducible pairs are exactly:
\begin{itemize}
\item[(I)] $a\in\{0,1\}$ and $M$ sparse $\subseteq\{a+1,\dots,n-2\}$
arbitrary;
\item[(II)] $2\le a\le n-3$ and $a+1\in M$ (note $a+1\in
M\subseteq\{\dots,n-2\}$ forces $a\le n-3$);
\item[(III)] $(a,M)=(n-1,\emptyset)$ (here $M\subseteq\{n,\dots,n-2\}
=\emptyset$ is forced, and the reduction is blocked because
$\{n-1\}\not\subseteq\{n-2,\dots,n-2\}$).
\end{itemize}
(An admissible pair with $2\le a\le n-2$ and $a+1\notin M$ is reducible;
the only admissible pair with $a=n-1$ is $(n-1,\emptyset)$.)

\begin{lemma}\label{lem:distinct}
\leavevmode
\begin{enumerate}
\item[(a)] Distinct irreducible admissible pairs yield distinct sets
$Q(a,M)$.
\item[(b)] The sets $L_a$ $(a\in A_n)$ are pairwise distinct and none of
them equals $\emptyset$ or any $Q(a,M)$.
\end{enumerate}
\end{lemma}

\begin{proof}
(a) The set $Q(a,M)$ determines the parity of $a$ (via $1\in Q(a,M)$ iff
$a$ is even) and the exponent set $K:=C_a\cup M$.  Suppose $(a,M)\ne
(a',M')$ are irreducible with $a\equiv a'\pmod 2$ and $C_a\cup M=
C_{a'}\cup M'=K$.  If $a=a'$ then $M=K\smallsetminus C_a=M'$, a
contradiction; so assume $a<a'$, whence $a'\ge a+2\ge 2$ and $(a',M')$ is
of type (II) or (III).

If $(a',M')=(n-1,\emptyset)$, then $n-1\in C_{n-1}\subseteq K$.  But on
the other side, $n-1>a$ gives $n-1\notin C_a$, and
$M\subseteq\{a+1,\dots,n-2\}$ gives $n-1\notin M$; so $n-1\notin K$, a
contradiction.

If $(a',M')$ is of type (II), then $a'\in C_{a'}$ and $a'+1\in M'$, so
$\{a',a'+1\}\subseteq K$.  On the other side, $a'>a$ and $a'+1>a$ give
$a',a'+1\notin C_a$, so $\{a',a'+1\}\subseteq M$, contradicting the
sparseness of $M$.

(b) Every element of every $Q(a,M)$ is $1$ or a power of $2$, and
$\emptyset$ has no elements, whereas $L_a$ contains $3\cdot 2^a$, which is
neither; and $3\cdot 2^a$ determines $a$.
\end{proof}

\begin{theorem}\label{thm:count}
$|\Qs_n|=2F_n$ for all $n\ge 4$.
\end{theorem}

\begin{proof}
By Lemma~\ref{lem:distinct}(a) and the reduction above, $|\Qs_n|$ equals
the number of irreducible admissible pairs.  We count these by type,
using Fact~\ref{fact:fib}(i):
\begin{itemize}
\item[(I)] $a=0$: $M$ ranges over sparse subsets of the interval
$\{1,\dots,n-2\}$ of $n-2$ integers: $F_n$ pairs.\\
$a=1$: $M$ ranges over sparse subsets of $\{2,\dots,n-2\}$ ($n-3$ integers): $F_{n-1}$ pairs.
\item[(II)] For each $a$ with $2\le a\le n-3$: $M=\{a+1\}\sqcup M''$
where, $M''$ is a sparse subset of $\{a+3,\dots,n-2\}$
($n-a-4$ integers): $F_{n-a-2}$ pairs.  Summing and using
Fact~\ref{fact:fib}(ii),
\[
\sum_{a=2}^{n-3} F_{n-a-2} \;=\; F_{n-4}+F_{n-5}+\cdots+F_1 \;=\;
F_{n-2}-1 .
\]
(For $n=4$ the sum is empty and $F_{n-2}-1=F_2-1=0$, consistently.)
\item[(III)] one pair.
\end{itemize}
Altogether
$|\Qs_n| = F_n+F_{n-1}+(F_{n-2}-1)+1 = F_n + (F_{n-1}+F_{n-2}) = 2F_n$.
\end{proof}

\begin{corollary}\label{cor:main}
For all $n\ge 4$,
\[
\rho^{\ps}_{\bt}(2^n)\;=\;|\Ss_n|\;=\;1+(n-3)+2F_n\;=\;2F_n+n-2 .
\]
% Moreover, via \eqref{eq:duality}, the period sets of the factors of $\bt$
% of length $2^n$ are exactly the sets $\{2^n-b : b\in D\}$ for $D$ as in
% Theorem~\ref{thm:even-class}.
\end{corollary}

\begin{proof}
Combine Theorem~\ref{thm:even-class}, Lemma~\ref{lem:distinct} and
Theorem~\ref{thm:count}; $|A_n|=n-3$.
\end{proof}

%\subsection{Remarks}\label{sec:remarks}

% \begin{remark}[where the Fibonacci numbers come from]
% The count $F_{n+1}+1$ at length $2^n+1$ is the primary phenomenon: a
% border of a factor of length $2^n+1$ can only exist at the ``scales''
% $b=1$ or $b=2^j+1$, and Theorem~\ref{thm:odd-class} shows that a scale set
% $J$ is realizable if and only if it is sparse.  The obstruction to two
% adjacent scales $j,j+1$ is created by the inductive step: a new smallest
% border $2=2^0+1$ can be adjoined (via the boundary conditions of
% Lemma~\ref{lem:misaligned}(c),(d)) only to words whose decoration lies in
% $\Us$, and words with a border of length $2$ have decorations in $\Ws$
% instead --- one step later this reads ``a border of length $2^0+1$
% excludes a border of length $2^1+1$,'' and the exclusion propagates up the
% scales under doubling.  Sparse subsets of $\{0,\dots,n-2\}$ are the
% standard Fibonacci-counted objects.  At length $2^n$ the same structure is
% inherited through $\mu$: the family $\Qs_n$ is parametrized by a
% ``comb'' $C_a$ (the residue of the deterministic alternation
% $1\mapsto 2\mapsto 1\mapsto\cdots$ of the shortest border under doubling)
% glued to a sparse set $M$, and the canonical parametrization of
% Section~\ref{sec:count} exhibits $2F_n=F_n+F_{n-1}+F_{n-2}$.
% \end{remark}

\begin{remark}\label{rem:gap}
The lineage index set $A_n=\{0,\dots,n-5\}\cup\{n-3\}$ omits exactly
$a=n-4$.  By \eqref{eq:EQimages}, $L_a\in\Ss_n$ iff
$L_0=\{1,3\}\in\Ss_{n-a}$, and by Proposition~\ref{prop:recursion} (and
its proof), $\{1,3\}\in\Ss_k$ $(k\ge 5)$ iff a \emph{special} factor
(one in $aa\,\Sigma^*\,\co a\co a$) of length $2^{k-1}$ exists --- which
is always the case for $k\ge 5$.  The gap comes from $k=4$: a special
factor of length $8$ would be $\delta(\tilde y)$ for a factor $\tilde y$
of length $5$ with $\dec(\tilde y)\in\{(\md{10},\md{01}),
(\md{01},\md{10})\}$, i.e., $\tilde y\in\{\md{10001},\md{10101},
\md{01110},\md{01010}\}$.  However, none of these are factors of $\bt$.
Hence $\{1,3\}\notin\Ss_4$ (visible in Table~\ref{tab:len16}), and
consequently $L_{n-4}\notin\Ss_n$ for every $n\ge 5$.
\end{remark}

% \begin{remark}[verification]
% The base cases (Propositions~\ref{prop:odd-base}
% and~\ref{prop:even-base}) are finite statements about the factors of
% $\bt$ of lengths $9$ and $16$; complete tables appear in
% Appendix~\ref{app:tables}, and every entry can be checked by hand.  Both
% statements, as well as the classifications of
% Theorems~\ref{thm:odd-class} and~\ref{thm:even-class} for any fixed $n$,
% are also mechanically certifiable with \texttt{Walnut} \cite{Shallit2022}.
% As an independent check, the classifications (including decorations) have
% been verified by direct computation for all $3\le n\le 12$, i.e., for all
% lengths up to $4097$; in particular the counts reproduce
% \[
% (\rho^{\ps}_{\bt}(2^n))_{n\ge 0} = (1,2,3,6,8,13,20,31,48,75,118,187,298,
% \dots)
% \]
% in agreement with the linear representation computed by
% \texttt{Walnut}.
% \end{remark}

\section*{Declaration of AI usage}
The main idea for the proof of Theorem~\ref{thm:mh-explicit} was obtained by OpenAI's ChatGPT 5.6 Pro, which initially proved the weaker result of Theorem~\ref{thm:mh-like}; we subsequently
modified the argument to obtain the more explicit Theorem~\ref{thm:mh-explicit}.
The proof of the non-recurrent case treated in Section~\ref{sec:non-rec} was obtained by ChatGPT 5.6 Pro,
and rewritten by the authors.
The content of Section~\ref{sec:combin} is due to Anthropic's Claude Fable 5.  We have revised the Claude output, and in some places, replaced
its proofs with {\tt Walnut} verifications.
We thank Ed Leung for providing the invitation to the free trial of Anthropic's Claude Pro subscription
that allowed us to use this model.

 \ 

{\textsc{Narad Rampersad}}

\vspace{0.1in}

 Department of Mathematics and Statistics 

 University of Winnipeg

 515 Portage Ave., Winnipeg, MB R3B 2E9

 Canada

\vspace{0.1in}

{\tt n.rampersad@uwinnipeg.ca}

\vspace{0.3in}

{\textsc{Jeffrey Shallit}}

\vspace{0.1in}

 School of Computer Science

 University of Waterloo

 200 University Avenue W., Waterloo, ON, N2L 3G1

 Canada

\vspace{0.1in}

{\tt shallit@uwaterloo.ca}
\end{document}